\documentclass[journal]{new-aiaa}
\usepackage{graphicx,amsmath,mathtools,booktabs,tabularx,array,xcolor,xurl}

\hypersetup{hidelinks,pdftitle={A Fully Condensed Dual Semismooth Newton Method for Second-Stage Ascent and Vertical Landing},pdfauthor={Wen-Bo Li, Zi-Qi Xu, Dai Shen, Ji-Chao Tian}}
\newcommand{\R}{\mathbb{R}}
\newcommand{\T}{^{\mathsf T}}
\newcommand{\norm}[1]{\lVert #1\rVert}
\newcommand{\abs}[1]{\lvert #1\rvert}
\newcommand{\bq}{\bar q}
\newcommand{\bt}{\bar\tau}
\newcommand{\dd}{\mathrm{d}}
\newcommand{\diag}{\operatorname{diag}}
\newcommand{\clip}{\operatorname{clip}}
\newcommand{\argmin}{\operatorname*{arg\,min}}
\newcommand{\med}{\operatorname{med}}
\newcommand{\half}{\tfrac12}
\newcommand{\degr}{^{\circ}}

\newcommand{\tnote}[1]{\par\smallskip\begin{minipage}{.97\linewidth}\footnotesize\raggedright #1\end{minipage}}
\newcommand{\ts}{\small\setlength{\tabcolsep}{5pt}\renewcommand{\arraystretch}{1.16}}
\allowdisplaybreaks[2]
\title{A Fully Condensed Dual Semismooth Newton Method for Second-Stage Ascent and Vertical Landing}

\author{Wen-Bo Li\textsuperscript{a},\enspace
        Zi-Qi Xu\textsuperscript{b},\enspace
        Dai Shen\textsuperscript{b},\enspace
        Ji-Chao Tian\textsuperscript{a,*}}
\affil{\textsuperscript{a}\,Beijing Yushi Space Aerospace Technology Co., Ltd., Beijing, China\\
       \textsuperscript{b}\,School of Astronautics, Beihang University, Beijing, 102206, China\\
       \textsuperscript{*}\,Corresponding author}
\begin{document}
\maketitle
\begin{abstract}
Eliminating the state history from a trajectory optimization problem still leaves a thrust vector at each control point. We propose a fully condensed dual semismooth Newton method (\mbox{FC-DSSN}) for missions with local thrust limits and few terminal constraints. For given multipliers, the method recovers each thrust vector independently and computes the burn duration by scalar projection. The Newton system has four unknowns for second-stage orbit insertion and six for vertical landing with drag. We compared FC-DSSN with condensed proportional--integral projected gradient (C-PIPG), OPTIMake, and sequential convex programming with ECOS on three grids per mission. Across 500 perturbed initial states per mission, FC-DSSN achieved median single-thread solve times of 0.265~ms for 400-node ascent and 0.181~ms for 121-node landing. Median paired speedups over C-PIPG were 6.42 and 6.39, respectively. All four methods met the discrete terminal tolerances. After independent propagation, each method passed all 500 fine-grid landing tests. No ascent trajectory met the one-meter apsis tolerances. At 400 nodes, the 95th-percentile apogee error was about 212~m for all four methods. An exact integral of thrust acceleration accounts for most of the cutoff velocity discrepancy and provides a check on grid accuracy.
\end{abstract}


\section*{Nomenclature}
\begin{singlespace}
\noindent\begin{tabularx}{\linewidth}{@{}l@{\quad=\quad}X@{}}
$N,\ n_u$ & numbers of state nodes and independent three-component thrust vectors\\
$x_k,\ q_k$ & state and normalized thrust vector, with a bar denoting the reference iterate\\
$t_f,\ \tau$ & burn duration and its nondimensional value $t_f/t_s$\\
$c,\ b$ & scaled terminal mismatch and temporary terminal buffer\\
$K_k,\ h$ & condensed sensitivity block for thrust and column for duration\\
$P_k,\ \gamma_k$ & local quadratic weight and coefficient of thrust magnitude\\
$\lambda,\ p$ & dual vector and its dimension in the condensed subproblem\\
$\Phi_k,\ J_k$ & local thrust response and a derivative selected on its active branch\\
$F,\ M$ & dual residual and its negative generalized Jacobian\\
\end{tabularx}
\end{singlespace}

\section{Introduction}\label{sec:intro}
A second stage must reach an orbit with prescribed perigee, apogee, and inclination. Where it enters that orbit is free. A landing vehicle must bring three position and three velocity components to zero. Both missions admit many more thrust commands than there are terminal conditions. For example, a 400-node ascent trajectory has 399 thrust vectors and a free burn duration, yet only three scalar conditions define the target orbit. The computational question is how to use those few conditions to coordinate the entire thrust history.

Convex formulations of powered descent \citep{acikmese2007convex} and sequential convex approximations for nonlinear flight problems \citep{liu2014solving,malyuta2021advances} provide a starting point. The scope for reducing the problem depends on how the flight constraints couple successive commands. In launch vehicle ascent, for instance, heat-flux and splashdown constraints introduce requirements along the trajectory or at intermediate events \citep{benedikter2022}. We consider a class of problems in which each thrust limit applies at a single control point. Once the linearized dynamics have been eliminated, the remaining coupling comes from the terminal conditions, a shared burn duration, and, in ascent, a scalar regularization term.

Existing approaches exploit different parts of this structure. Customized interior-point methods exploit sparsity in the trajectory equations \citep{dueri2017customized}. Proportional--integral projected gradient (PIPG) and its extrapolated variant use projections and matrix--vector products \citep{yu2022pipg,yu2023xpipg}. Recent powered-descent studies combined projected iterations with dynamics condensation \citep{li2026microsecond,li2026submillisecond}. The resulting subproblems contain no state history, but each inner iteration still updates the full vector of control variables.

Dual Newton methods provide a way to coordinate local minimizations. Frasch et al.\ \citep{frasch2015} used multipliers on the equations linking adjacent stages, and Kouzoupis et al.\ \citep{kouzoupis2015} combined that approach with block condensing. Newton-PIPG \citep{luo2025} applies Newton steps to a projected fixed-point equation. Here we first eliminate the entire chain of linearized dynamics. For a given set of endpoint multipliers and, in ascent, one additional scalar, each thrust command then solves a three-dimensional minimization. The duration follows from a scalar projection. This choice of unknowns keeps the order of the Newton system independent of the grid.

We develop this approach as the fully condensed dual semismooth Newton method (FC-DSSN) for sequential convex programming (SCP). We derive how changes in thrust magnitude, direction, and duration contribute to the same small Newton matrix. A saturated engine illustrates why the distinction matters. It can still steer even when it cannot increase its thrust. Retaining this directional sensitivity allows the method to account for thrust limits locally. The resulting systems have order four for ascent and six for landing.

We evaluate the method at two levels. First, we compare the time required by four implementations to return a trajectory that meets common discrete terminal tolerances. Separate experiments examine how multiplier reuse affects iteration counts and how regularization affects the landing throttle transition. Second, we integrate the returned commands independently and reapply the same terminal tests. This last step determines whether the grid resolves the endpoint to the accuracy required by each mission.
\section{Two Flight Problems with Free Burn Duration}\label{sec:problems}

Both problems use the dimensionless thrust vector $q=T/T_{\max}$ and a free burn duration $t_f$. In ascent, the second stage steers at a prescribed mass flow, so burn duration alone determines propellant consumption. In landing, the vehicle also throttles. Its mass at any instant therefore depends on the preceding thrust history. Table~\ref{tab:mission} gives the nominal conditions in the coordinate frame of each mission.

\begin{table}[!htbp]\centering\ts
\caption{Nominal flight conditions. Components follow the local $x,y,z$ order.}\label{tab:mission}
\begin{tabular*}{\linewidth}{@{\extracolsep{\fill}}lll@{}}
\toprule
Quantity & Upper-stage ascent & Vertical landing\\\midrule
Initial position, m & $(101400.346,54547.006,-7980.076)$ & $(500,2500,500)$\\
Initial velocity, m/s & $(1645.880,933.776,-61.728)$ & $(-49.503,-197.987,-49.503)$\\
Initial mass, kg & 101918.38 & 32000\\
Propellant or dry limit, kg & 85851.01 available & 25600 dry mass\\
Rated thrust, kN & 795 & 845\\
Exhaust parameter & $c_e=3363$ m/s & $I_{\rm sp}=282$ s\\
Terminal position/velocity & Specified orbit & Both zero\\
Control support & One vector per interval & One vector per node\\
State nodes $N$ & 100, 200, 400 & 31, 61, 121\\
\bottomrule
\end{tabular*}
\tnote{Initial vectors are rounded for display. Calculations use the full-precision input records.}
\end{table}

\subsection{Upper-stage orbit insertion}\label{sec:ascmodel}

We use an inertially fixed frame whose $x$ and $y$ axes point along the launch azimuth and the local zenith at the reference epoch. Let $r$ denote position relative to the launch-site reference vector $R_0$. The geocentric position is $R=R_0+r$, and $v$ is the inertial velocity. Under central gravity and thrust, the equations of motion are
\begin{align}
 \dot R&=v,\qquad \dot v=-\mu R/\norm{R}^3+T_0q/m(t), \qquad \norm{q}\le 1, \label{eq:asc}\\
 m(t)&=m_0-\dot m_p t-m_F{\bf 1}_{t\ge t_e},\qquad
 \dot m_p=T_0/c_e . \label{eq:amass}
\end{align}
Here $\mu=3.986004418\times10^{14}$~m$^3$/s$^2$ and $T_0=T_{\max}$. A 2215.66~kg fairing separates at $t_e=29$~s. Equation~\eqref{eq:amass} prescribes mass as a function of time, leaving six dynamic states. We minimize $t_f$ subject to $t_e<t_f\le 85851.01/\dot m_p$. At constant mass flow, this is equivalent to minimizing propellant consumption. The unit-ball relaxation allows the thrust magnitude to fall below its rated value while mass flow remains fixed. We therefore check the minimum computed thrust ratio across all ascent trajectories.

Let $h_o=R\times v$, $\mathcal E=\norm v^2/2-\mu/\norm R$, $a=-\mu/(2\mathcal E)$, and $e=\norm{v\times h_o/\mu-R/\norm R}$. At cutoff we require
\begin{equation}
 a(1-e)-L=h_p^\star,\qquad a(1+e)-L=h_a^\star,\qquad
 p_E\T h_o/\norm{h_o}=\cos i^\star . \label{eq:orbit}
\end{equation}
The target perigee and apogee altitudes are 197.4576 and 250.0000~km, respectively, and the inclination is $21\degr$. The line of apsides and the insertion point on the ellipse are free. We scale length by the reference Earth radius $L=6371008.77138$~m, velocity by $V=\sqrt{\mu/L}$, and time by $t_s=L/V$. The launch-site vector (m) and the unit vector along Earth's rotation axis in this frame are
\begin{equation}
 R_0=\begin{bmatrix}1876.204041\\6375736.506692\\13365.686323\end{bmatrix},\qquad
 p_E=\begin{bmatrix}-0.130959092\\0.335410464\\-0.932925258\end{bmatrix}.
\end{equation}

\subsection{Vertical landing with aerodynamic drag}\label{sec:landmodel}

The landing point is the origin and $e_y$ points upward. The state is $x=(r,v,m)$. With no wind or lift, the equations of motion are
\begin{equation}
 \dot r=v,\qquad \dot v=-g_0 e_y+\frac{T_{\max}q+D_a}{m},\qquad
 \dot m=-\frac{T_{\max}}{I_{\rm sp}g_0}\norm q .\label{eq:land}
\end{equation}
We take $g_0=9.80665$~m/s$^2$. Above a speed of 1~m/s the drag force is
$D_a=-\half\rho_0\exp[-\max(r_y,0)/H]SC_D\norm v\,v$,
with $\rho_0=1.225$~kg/m$^3$, $H=8500$~m, $S=10.75210086$~m$^2$, and $C_D=1.5$. All four implementations set drag to zero at and below the speed threshold.

We minimize propellant consumption, $m_0-m(t_f)$, subject to $r(t_f)=v(t_f)=0$ and a burn duration of 15--45~s. The throttle and pointing limits are
\begin{equation}
 0.1\le\norm q\le1,\qquad e_y\T q\ge\norm q\cos45\degr . \label{eq:shell}
\end{equation}
The thrust vector can tilt to cancel lateral velocity. The flight objective contains no penalty on thrust variation or thrust energy. Mass decreases monotonically, so its minimum occurs at touchdown. The condensed solvers check the dry-mass margin after propagation. This bound was inactive in every accepted trajectory.

\subsection{Discretization and control reconstruction}\label{sec:grid}

All transcriptions use the implicit trapezoidal rule. With $f$ the physical right-hand side and $\Delta t_k=t_{k+1}-t_k$, the interval defect is
\begin{equation}
 d_k=x_{k+1}-x_k-\frac{\Delta t_k}{2}
 \big[f(x_k,q_k^-,t_k)+f(x_{k+1},q_k^+,t_{k+1})\big]=0 .
 \label{eq:trap}
\end{equation}
In ascent, $q_k^-=q_k^+=q_k$. We place fairing separation at node 8, 16, or 32 on the respective grids, counting from zero, and space the nodes uniformly on each side of the event. The interval ending at separation uses the pre-jettison mass at its right endpoint. The next interval starts with the reduced mass. Thus no quadrature interval spans the mass discontinuity. Only the grid after separation stretches as $t_f$ changes.

Landing uses nodal commands $q_k^-=q_k$ and $q_k^+=q_{k+1}$. Let $\Delta s=1/(N-1)$, $t_s=30$~s and $\tau=t_f/t_s$. Applying the same quadrature to the mass equation gives
\begin{equation}
 J_N=\tau\sum_{k=0}^{N-1}\omega_k\norm{q_k},\qquad
 \omega_k=\begin{cases}\Delta s/2,&k=0,\ N-1,\\ \Delta s,&\text{otherwise}.\end{cases}
 \qquad
 \Delta m=\frac{T_{\max}t_s}{I_{\rm sp}g_0}J_N .\label{eq:massfuel}
\end{equation}
For independent propagation, we hold the ascent command constant over each interval. In landing, we interpolate the magnitude $\sigma$ and the two angles $\theta,\phi$ linearly in time and reconstruct the command as
\begin{equation}
 q=\sigma(\sin\theta\cos\phi,\ \cos\theta\cos\phi,\ \sin\phi)\T .
 \label{eq:reconstruct}
\end{equation}
This interpolation preserves the magnitude bounds. On the upward branch, $\log(\cos\theta)+\log(\cos\phi)$ is concave, so its value between nodes stays above the lower limit imposed by the pointing cone. Interpolating Cartesian components directly could violate the minimum-thrust constraint between two nonparallel commands at the lower bound.
\section{Fully Condensed Dual Semismooth Newton Method}\label{sec:method}

A change in thrust affects the terminal state through two mechanisms. The dynamics determine how strongly a given impulse affects the endpoint. The active thrust limits determine which changes in that impulse the engine can deliver. FC-DSSN combines the corresponding sensitivities in a matrix whose dimension depends on the number of coupled conditions.

\subsection{Eliminating the state history}

At each SCP iteration, we propagate the reference controls and duration from the prescribed initial state. Linearizing the interval defect in Eq.~\eqref{eq:trap} about the resulting trajectory and solving for the next state increment gives
\begin{equation}
 \delta x_{k+1}=A_k\delta x_k+B_k^-\delta q_k^-+B_k^+\delta q_k^+
                   +s_k\delta\tau+d_k^0,\qquad \delta x_0=0 .
 \label{eq:rec}
\end{equation}
For example, with $W_k=\partial d_k/\partial x_{k+1}$, we have
$A_k=-W_k^{-1}\partial d_k/\partial x_k$ and $d_k^0=-W_k^{-1}d_k$. We assume that each $W_k$ is nonsingular and evaluate these products by solving small linear systems. The time column accounts for changes in interval length and any explicit dependence of mass on time.

Let $\delta w$ stack the $n_u$ control increments followed by $\delta\tau$. Denote the Jacobian of the terminal residual with respect to $x_{N-1}$ by $C_f$. Set $R_{N-1}=C_f$, initialize the blocks of $G$ to zero, and initialize $c$ to the reference terminal residual. For $k=N-2,\ldots,0$, accumulate
\begin{equation}
 R_k=R_{k+1}A_k,\qquad
 G_{i^\pm(k)}\gets G_{i^\pm(k)}+R_{k+1}B_k^\pm,\qquad
 G_\tau\gets G_\tau+R_{k+1}s_k,\qquad c\gets c+R_{k+1}d_k^0 .
 \label{eq:back}
\end{equation}
The update involving $B_k^\pm$ is applied once for each interval endpoint. In ascent both contributions enter the same block, $i^-(k)=i^+(k)=k$. In landing the two indices are $k$ and $k+1$, respectively. The resulting affine map $G\delta w+c$ gives exactly the same predicted terminal mismatch as the full linearized state recurrence. The number of rows carried through the sweep is independent of the grid.

\subsection{Building a convex local problem}

We scale the two apsis errors by $L$ and the cosine-of-inclination error by $\sin i^\star$. For landing, we divide the position and velocity errors by 500~m and 50~m/s, respectively. A temporary buffer $b$ keeps the subproblem feasible when the available thrust cannot remove the predicted error in one step. Its penalty increases while the endpoint remains outside tolerance. Both missions lead to the convex subproblem
\begin{equation}
\begin{aligned}
\min_{q,\delta\tau,b}\quad
 &\sum_{k=0}^{n_u-1}\left(\frac{P_k}{2}\norm{q_k-\bq_k}^2+\gamma_k\norm{q_k}\right)
   +c_\tau\delta\tau+\frac{w_t}{2}\delta\tau^2
   +\frac{\rho}{2}\norm b^2+\mathcal R(\delta w)\\
\text{subject to}\quad
 &G\delta w+c+b=0,\quad q_k\in\mathcal Q_k,\quad
 \delta\tau\in\mathcal I=[\tau_{\min}-\bt,\tau_{\max}-\bt] .
\end{aligned}\label{eq:primal}
\end{equation}
The coefficients are given in Table~\ref{tab:weights}. The positive weights $P_k$ and $w_t$ limit departures from the reference control and duration. The gradients of these proximal terms vanish at a fixed point. We evaluate propellant consumption from the physical mass law.

\begin{table}[!htbp]\centering\ts
\caption{Local model used by FC-DSSN. The index $k$ refers to a control block.}\label{tab:weights}
\begin{tabular*}{.98\linewidth}{@{\extracolsep{\fill}}lll@{}}
\toprule
Term & Ascent & Landing\\\midrule
Number of control blocks $n_u$ & $N-1$ & $N$\\
Control weight $P_k$ & $0.02/(N-1)$ & $30(0.003)\omega_k$\\
Magnitude weight $\gamma_k$ & $0$ & $\bt\,\omega_k$\\
Time slope $c_\tau$ & $1$ & $\sum_k\omega_k\norm{\bq_k}$\\
Time weight $w_t$ & $1$ & $1$\\
Buffer weight $\rho$, initial to cap & $10^6$ to $10^{14}$ & $50$ to $2\times10^6$\\
Extra curvature $\mathcal R$ & $\half w_e(a_e\T\delta w)^2$, $w_e=60$ & $0$\\
Physical terminal equations & $3$ & $6$\\
\bottomrule
\end{tabular*}
\end{table}

In landing, the terms weighted by $c_\tau$ and $\gamma_k$ capture the first-order variation of Eq.~\eqref{eq:massfuel} with duration and thrust magnitude. To keep every local solution above the physical minimum thrust, we replace the nonconvex lower bound by a supporting plane. With $n_k=\bq_k/\norm{\bq_k}$ and $\sigma_0=0.1$, the resulting set is
\begin{equation}
 \mathcal Q_k=\{q:\ \norm q\le1,\ e_y\T q\ge \norm q\cos45\degr,\
                   n_k\T q\ge\sigma_0\} . \label{eq:controlset}
\end{equation}
The inequality $n_k\T q\le\norm q$ guarantees that every command in $\mathcal Q_k$ satisfies the physical lower bound. The supporting plane can exclude feasible directions during a single step. Updating its normal $n_k$ after each propagation allows the thrust direction to evolve over successive iterations.

In ascent, $\mathcal Q_k$ is the unit ball. For a nearly circular orbit, the eccentricity vector can rotate appreciably while the linearized apsis errors remain small. To control this motion, we penalize the in-plane tangential change in the eccentricity vector. In nondimensional terminal coordinates $R'=R/L$ and $v'=v/V$, define
\begin{equation}
 h'=R'\times v',\quad e_o=v'\times h'-R'/\norm{R'},\quad
 t_{\rm tan}=\frac{h'\times e_o}{\norm{h'\times e_o}},\quad
 a_e\T=t_{\rm tan}\T\frac{\partial e_o}{\partial x_f'}\frac{\partial x_f'}{\partial w}.
 \label{eq:ecc}
\end{equation}
We hold $t_{\rm tan}$ fixed when differentiating. To avoid normalizing a nearly zero vector when the orbit is close to circular, we substitute the normalized $h'\times R'$ if the cross product in Eq.~\eqref{eq:ecc} has norm below $10^{-10}$. Computing $a_e$ requires one additional row in the backward sweep of Eq.~\eqref{eq:back}. Although $a_e$ has $3(N-1)+1$ entries, the penalty depends only on the scalar $a_e\T\delta w$. It limits the change in orientation during an iteration while leaving the final orientation free.

\subsection{Eliminating thrust and duration}

Let $\lambda_f$ collect the multipliers on the buffered terminal equations in Eq.~\eqref{eq:primal}. Minimizing the Lagrangian over $b$ gives $b^\star=-\lambda_f/\rho$. In ascent, the rank-one penalty still couples all the control blocks. Introducing a scalar multiplier $\lambda_e$ separates them through the identity
\begin{equation}
 \frac{w_e}{2}(a_e\T\delta w)^2=
 \max_{\lambda_e\in\R}\left\{\lambda_e a_e\T\delta w-\frac{\lambda_e^2}{2w_e}\right\}.
 \label{eq:lift}
\end{equation}
At the maximum, $\lambda_e=w_e a_e\T\delta w$. This relation explains the fourth ascent unknown. It measures the tangential change in the eccentricity vector and adds no physical orbit constraint. Let $\lambda=(\lambda_f,\lambda_e)$ in ascent and $\lambda=\lambda_f$ in landing. With $K=[K_0\ \cdots\ K_{n_u-1}\ h]$, define
\begin{equation}
 (K,r_c,D)=
 \begin{cases}
 \left(\begin{bmatrix}G\\ a_e\T\end{bmatrix},
       \begin{bmatrix}c\\0\end{bmatrix},\diag(\rho^{-1}I_3,w_e^{-1})\right)&\text{ascent},\\[4pt]
 (G,c,\rho^{-1}I_6)&\text{landing}.
 \end{cases}\label{eq:K}
\end{equation}
Let $\psi$ collect the separable control and duration terms in Eq.~\eqref{eq:primal}. The dual problem is
\begin{equation}
 \max_{\lambda\in\R^p}\ d(\lambda),\qquad
 d(\lambda)=\min_{q_k\in\mathcal Q_k,\ \delta\tau\in\mathcal I}
 \left\{\psi(q,\delta\tau)+\lambda\T(r_c+K\delta w)-\half\lambda\T D\lambda\right\}.
 \label{eq:dual}
\end{equation}
For fixed $\lambda$, the inner minimization separates into $n_u$ independent thrust problems and one duration problem. Completing the square gives
\begin{align}
 z_k &=P_k\bq_k-K_k\T\lambda,\qquad
 q_k^\star=\Phi_k(z_k)=\argmin_{q\in\mathcal Q_k}
 \left\{\half P_k\norm q^2+\gamma_k\norm q-z_k\T q\right\}, \label{eq:phi}\\
 \delta\tau^\star&=\Pi_{\mathcal I}\!\left(-\frac{c_\tau+h\T\lambda}{w_t}\right).
 \label{eq:time}
\end{align}
Here $\Pi$ denotes Euclidean projection. The three entries of $K_k\T\lambda$ give the sensitivity of the multiplier-weighted residual to the local thrust components. Each block balances this sensitivity against the cost of propellant and the penalty for departing from the reference command.

Thus only the multipliers must be found simultaneously. Equations~\eqref{eq:phi} and \eqref{eq:time} then recover the control history and duration for nonlinear propagation.

\subsection{Thrust sensitivity at active limits}\label{sec:response}

For ascent, the local minimization reduces to a projection onto the unit ball. With $l=\norm{z_k}$ and $q^\star=q_k^\star$, the command and a branch derivative with respect to $z_k$ are
\begin{equation}
 q^\star=\frac{z_k}{\max(P_k,l)},\qquad
 J_k=\begin{cases}
 I_3/P_k,&l\le P_k,\\
 (I_3-q^\star q^{\star\mathsf T})/l,&l>P_k .
 \end{cases}\label{eq:ball}
\end{equation}
On the saturated branch, $I_3-q^\star q^{\star\mathsf T}$ projects onto the plane perpendicular to thrust. A radial perturbation has no first-order effect, whereas a transverse perturbation steers the vehicle. This block contributes at most two independent directions to the Newton matrix.

For landing, temporarily omit the minimum-thrust plane and project $z_k$ onto the pointing cone $\mathcal K$. With $u=\Pi_{\mathcal K}(z_k)$, the solution is
\begin{equation}
 q^0=\min\!\left(1,\frac{(\norm u-\gamma_k)_+}{P_k}\right)\frac{u}{\norm u},
 \qquad q^0=0\ \text{if }u=0. \label{eq:soft}
\end{equation}
For a given magnitude, the projected direction maximizes $z_k\T q$ over the cone. Minimizing over magnitude then gives Eq.~\eqref{eq:soft}. If $n_k\T q^0\ge\sigma_0$, the solution is $q^\star=q^0$. Otherwise the plane is active and $n_k\T q^\star=\sigma_0$. When the pointing cone is inactive, let $u_t=(I-n_kn_k\T)z_k$. The solution lies in the plane and satisfies
\begin{equation}
 q^\star=\sigma_0 n_k+\ell\,u_t/\norm{u_t},\quad
 P_k\ell+\frac{\gamma_k\ell}{\sqrt{\sigma_0^2+\ell^2}}=\norm{u_t} .
 \label{eq:tangent}
\end{equation}
The left side of the scalar equation increases strictly with $\ell$. We solve for $\ell$ and clip it to $[0,\sqrt{1-\sigma_0^2}]$. The tangential term vanishes at $u_t=0$. If the resulting command violates the pointing cone, we enforce the plane and cone simultaneously as described in Appendix~\ref{sec:deriv}. The active plane fixes the normal component of thrust. Its tangential components can still change, so setting the entire derivative to zero would remove a feasible steering response.

\subsection{Solving for four or six multipliers}

Positive $P_k$ and $w_t$ ensure unique minimizers in Eqs.~\eqref{eq:phi} and \eqref{eq:time}. Differentiating the minimized value in Eq.~\eqref{eq:dual} with respect to the multipliers gives the dual gradient \citep{boyd2004convex},
\begin{equation}
 F(\lambda)=\nabla d(\lambda)=r_c+\sum_k K_k(q_k^\star-\bq_k)
                    +h\delta\tau^\star-D\lambda .\label{eq:F}
\end{equation}
The first rows of $F$ are the scaled terminal errors predicted by the linearized model after including $b^\star$. In ascent, the last row measures consistency with Eq.~\eqref{eq:lift}. At $F=0$, the local minimizers and their multipliers satisfy the optimality conditions of Eq.~\eqref{eq:primal}. The buffer can still be nonzero. Physical acceptance therefore requires a separate test on the propagated trajectory.

On a smooth branch, let $\chi$ equal one when the duration is free and zero when a time bound is active. At a switch we select a limiting branch derivative \citep{qi1993}. Since $z_k$ changes by $-K_k\T\Delta\lambda$, each thrust block contributes $-K_kJ_kK_k\T$ to the derivative of $F$. Writing $M$ for the negative derivative yields the Newton update
\begin{equation}
 M=D+\sum_k K_kJ_kK_k\T+\frac{\chi}{w_t}hh\T,\qquad
 M\Delta\lambda=F,\qquad
 \lambda^+=\lambda+\alpha\Delta\lambda .\label{eq:newton}
\end{equation}
Each $\Phi_k$ is the gradient of the convex conjugate of the local cost including its set indicator. Its smooth derivatives are symmetric positive semidefinite, and their limits retain this property. Consequently, for any nonzero $v$,
\begin{equation}
 v\T Mv=v\T Dv+\sum_k(K_k\T v)\T J_k(K_k\T v)
       +\chi(h\T v)^2/w_t>0 .\label{eq:spd}
\end{equation}
For finite positive penalties, $D$ keeps $M$ positive definite even when several thrust components saturate. The dual is strongly concave and has a unique maximizer. Away from the root, the Newton direction increases the dual objective to first order. As $\rho$ grows, the smallest diagonal entry of $D$ can become very small. We scale $M$ by its diagonal before Cholesky factorization and test convergence using the original residual.

For a fixed convex subproblem, strong convexity makes $\Phi_k$ Lipschitz continuous with constant at most $1/P_k$. The ball, cone, plane, and norm cost admit descriptions by polynomial equalities and inequalities with auxiliary variables, so the graph of the unique minimizer is semialgebraic. Such Lipschitz maps are semismooth \citep{bolte2009}. The duration projection is piecewise linear. These properties justify using limiting derivatives at changes in the active set. With nonsingular limiting derivatives, exact linear solves, and eventual full steps, the local semismooth Newton convergence rate is superlinear \citep{qi1993}. This rate applies only to the inner iteration with a fixed reference trajectory.

We start with $\alpha=1$ and halve it until the dual objective increases by at least $10^{-4}\alpha F\T\Delta\lambda$ up to roundoff, or the trial residual meets the inner tolerance. We first solve with a free duration. If this solution violates a time bound, we repeat the solve with the bound active in Eq.~\eqref{eq:time}.

\subsection{Cost of a complete update}\label{sec:cost}

For a fixed state dimension, the backward sweep costs $O(N)$ operations. Each residual evaluation requires $O(n_u p)$ work, assembly of $M$ costs $O(n_u p^2)$, and its dense factorization costs $O(p^3)$. The sensitivity blocks occupy $O(n_u p)$ storage. Thus full condensation fixes the order of the linear solve while retaining a linear pass over the commands for fixed $p$. Total latency also depends on line searches, nonlinear propagation, and the numbers of inner and outer iterations. Table~\ref{tab:alg} summarizes the complete solve.

State constraints at every node could make $p$ grow with grid size. A thrust slew limit would couple adjacent commands and prevent the independent minimizations in Eq.~\eqref{eq:phi}. The present formulation excludes both types of constraints.

\begin{table}[!htbp]\centering\ts
\caption{One independent trajectory solve with FC-DSSN}\label{tab:alg}
\begin{tabularx}{.98\linewidth}{@{}rX@{}}
\toprule
Step & Operation\\\midrule
1 & Initialize thrust and duration from the current input. Propagate the nonlinear trapezoidal dynamics.\\
2 & Linearize at the propagated reference and accumulate the terminal rows backward using Eq.~\eqref{eq:back}. Include the tangential row in ascent.\\
3 & Initialize the multipliers or reuse the last terminal multipliers from this solve. Set the ascent soft multiplier to zero.\\
4 & Evaluate each thrust response and the duration, then form $F$. If $\norm F_\infty$ exceeds the inner tolerance, assemble $M$, solve Eq.~\eqref{eq:newton}, backtrack, and repeat step 4.\\
5 & Recover the complete command and propagate the original nonlinear model from the initial state. Check physical bounds and terminal conditions.\\
6 & Return the accepted trajectory when the mission-specific stopping test is met. Otherwise, update the reference and buffer weight and return to step 2. Report failure if a required inner solve fails.\\
\bottomrule
\end{tabularx}
\end{table}
\section{Experimental Design}\label{sec:experiment}

\subsection{Initialization and stopping criteria}

Each solve starts directly on the requested grid. For ascent, we set the initial duration to 362.90~s and estimate the steering direction from the required velocity change and the reference gravity. For landing, we initialize the duration to $1.4r_{0,y}/\abs{v_{0,y}}$ clipped to 15--45~s. In ascent, FC-DSSN initializes the terminal multipliers at $-h_f/\norm{h_f}^2$ for $h_f\ne0$, where $h_f$ contains the three terminal entries of $h$. This choice balances the first-order time cost. In landing, the initial multipliers follow from an unconstrained quadratic approximation using the fuel gradient along each reference direction (Appendix~\ref{sec:seed}). FC-DSSN reuses terminal multipliers between successive SCP iterations within a solve. Each new initial state, repetition, and grid starts independently.

In ascent, FC-DSSN terminates the inner iteration when $\norm F_\infty\le\clip(0.02\norm c_\infty,10^{-11},10^{-8})$, where $\clip(v,l,u)=\min(u,\max(l,v))$. The buffer penalty increases fivefold when the scaled terminal residual exceeds $10^{-8}$, up to the cap in Table~\ref{tab:weights}. To compare the four methods in physical units, we define
\begin{equation}
 E_A=\max\left\{\frac{\abs{h_p-h_p^\star}}{1~\mathrm m},
 \frac{\abs{h_a-h_a^\star}}{1~\mathrm m},
 \frac{\abs{i-i^\star}}{10^{-5}\,\mathrm{deg}}\right\} . \label{eq:ea}
\end{equation}
The ascent trajectory passes the common terminal test when $E_A<1$. The SCP implementations also require $\abs{\Delta t_f}<10^{-4}$~s, a maximum absolute change in any control component below $2\times10^{-4}$, and $\norm b_\infty<10^{-8}$.

For landing, the common test is $E_L<1$, where
\begin{equation}
 E_L=\max\left\{\frac{\norm{r_f}_\infty}{0.5~\mathrm m},
                 \frac{\norm{v_f}_\infty}{0.05~\mathrm{m/s}}\right\} . \label{eq:el}
\end{equation}
FC-DSSN uses an initial inner tolerance of $2\times10^{-5}$ and then sets it to $\clip(5\times10^{-7} E_L,2\times10^{-6},2\times10^{-5})$ using the preceding propagation. If the terminal test fails, the penalty increases fivefold up to its cap. A candidate must meet the terminal test and satisfy the physical bounds. Because the throttle transition can continue to sharpen after the first feasible iterate, all three landing SCP implementations retain the feasible trajectory with the lowest propellant consumption and allow up to four further outer iterations. They stop earlier if a feasible update improves the best fuel value by at most $0.02\%$ of the new best value. This stopping rule sets a practical resolution for fuel savings and offers no guarantee of global optimality.

\subsection{Comparison methods}

\textit{Condensed PIPG (C-PIPG).}
C-PIPG eliminates the same linearized state recurrence as FC-DSSN and retains the thrust vectors, duration, and buffer as primal variables. Diagonal scaling normalizes the control curvature, and a Cholesky transformation balances the terminal rows. The extrapolated primal iteration uses a projection in ascent and a joint proximal map for the norm cost and thrust constraints in landing \citep{yu2022pipg,yu2023xpipg}. The dual update uses the equality residual at the extrapolated control. The dual-to-primal step ratios are 20000 for ascent and 10 for landing, with relaxation factors of 1.60 and 1.55, respectively. In landing, C-PIPG uses single precision for vector operations in the inner loop and double precision for linearization and propagation. FC-DSSN uses double precision throughout. Both condensed ascent implementations use the same rank-one regularizer.

\textit{OPTIMake interior-point method (OM-IPM).}
The RTOPT solver \citep{optimake} acts directly on the full nonlinear transcription. The model retains nodal states and imposes equality constraints on local copies of the time variable. It uses the exact Lagrangian Hessian and an initial barrier parameter of 0.1. In ascent, prescribing the orbital energy and squared eccentricity gives the target ellipse in Eq.~\eqref{eq:orbit}. In landing, the thrust magnitude and two stereographic coordinates determine the command through
\begin{equation}
 q=\sigma\frac{(2a_s,\ 1-a_s^2-b_s^2,\ 2b_s)\T}{1+a_s^2+b_s^2},
 \quad a_s^2+b_s^2\le\tan^2(22.5\degr),\quad 0.1\le\sigma\le1 .
\end{equation}
This parameterization enforces the thrust limits directly. For ascent and landing, respectively, the equality tolerances are $10^{-8}$ and $10^{-6}$, the stationarity tolerances are $10^{-5}$ and $10^{-4}$, and the complementarity tolerances are $10^{-7}$ and $10^{-6}$. Both missions use an inequality tolerance of $10^{-6}$. We evaluate the common terminal tests after conversion to physical units.

\textit{Full-state SCP with ECOS (SCP-ECOS).}
At each SCP iteration, ECOS solves a second-order cone program with explicit interval dynamics \citep{domahidi2013ecos}. Conic epigraphs represent the quadratic terms and, in landing, the thrust norm. The implementation reuses sparse indices and symbolic factorizations within a solve. The primal, dual, and gap tolerances are $10^{-6}$ in ascent and $3\times10^{-6}$ in landing. The ascent control weight is $0.004/(N-1)$. In landing, SCP-ECOS and C-PIPG both use $30(0.005)\omega_k$. Section~\ref{sec:switch} examines how this choice affects the comparison with the default FC-DSSN weight.

Table~\ref{tab:dimension} distinguishes the dimension of the coupled FC-DSSN system from the number of primal variables stored by each alternative. For example, C-PIPG retains 399 three-component commands, one duration, and three buffers in ascent, for a total of 1201 entries.

\begin{table}[!htbp]\centering\ts
\caption{Quantities retained by each algorithm on the finest grids}\label{tab:dimension}
\begin{tabular*}{.98\linewidth}{@{\extracolsep{\fill}}llrr@{}}
\toprule
Method & Quantity counted & Ascent, $N=400$ & Landing, $N=121$\\\midrule
FC-DSSN & Coupled Newton unknowns & 4 & 6\\
C-PIPG & Primal entries after state elimination & 1201 & 370\\
OM-IPM & Nonlinear program variables & 4000 & 1331\\
SCP-ECOS & Conic program variables & 3602 & 1460\\\bottomrule
\end{tabular*}
\tnote{The last three rows give primal vector lengths. C-PIPG uses matrix--vector products, and both interior-point implementations factor sparse systems. These lengths alone cannot predict solve times.}
\end{table}

\subsection{Paired trials and independent checks}\label{sec:protocol}

For each mission, we applied all four methods to the same 500 perturbed initial states on each of three grids. In ascent, we drew independent uniform perturbations of up to $\pm1$~km for each position component and $\pm10$~m/s for each velocity component. In landing, we multiplied each initial position and velocity component by an independent uniform factor in $[0.9,1.1]$. The initial mass, vehicle parameters, atmosphere, and targets were fixed. Each nominal case was evaluated separately.

We ran optimized x64 builds with AVX2 on an Intel Core i7-10875H. Within each mission, the four methods ran serially in rotating order on one pinned logical processor. The two mission processes used different logical processors and overlapped for part of the experiment. Timing covered initial-guess construction, optimization, and trajectory recovery. It excluded model generation, one-time workspace setup, file access, and independent integration. After 20 warm-up calls per method, we timed 200 independent solves for each nominal case and five for each perturbed input. This yielded $6\times4\times(200+500\times5)=64800$ timed calls. We retained one trajectory per method, grid, and input for the solution checks.

For input $i$ and method $m$, let $t_{im}$ denote the median of the five measurements. We report the median and 95th percentile (P95) of these 500 input-level times. To compare methods at the same initial state, we form the time ratio for each input before taking its median,
\begin{equation}
 S_m=\med_{1\le i\le500}\left(t_{im}/t_{i,\mathrm{FC}}\right) . \label{eq:ratio}
\end{equation}
For the percentile bootstrap intervals, we resampled the 500 input indices as complete pairs with 10000 draws and seed 20261216. The intervals quantify sampling variation conditional on the processor and timing protocol.

We recomputed terminal errors, control bounds, and propellant consumption from the 12024 retained trajectories. The archived scaled dynamics defects were below $10^{-6}$. We then integrated each command from the initial state with an independent fourth-order Runge--Kutta scheme, taking eight equal steps per original interval and using the reconstruction in Sec.~\ref{sec:grid}. The integrator carried the state across all interval boundaries without resetting it to the optimized nodes. We compared the endpoint metrics with archived integrations using 16 and 32 subdivisions. The maximum discrepancies were below $10^{-4}$~m for either apsis, $10^{-6}$~m for the landing position norm, and $10^{-5}$~m/s for landing speed.
\section{Computational Performance}\label{sec:performance}
\subsection{Nominal trajectories}

FC-DSSN had the lowest median solve time on all six grids (Table~\ref{tab:nom}). On the finest ascent grid, median times were approximately 0.27, 1.75, 8.14, and 129~ms for FC-DSSN, C-PIPG, OM-IPM, and SCP-ECOS, respectively. The corresponding landing times were 0.18, 1.08, 3.26, and 104~ms. Refining the ascent grid from 100 to 400 nodes increased the nominal FC-DSSN propellant estimate by 4.05~kg, compared with a spread of only 0.76~kg among the four methods at 400 nodes. Section~\ref{sec:propagation} examines the effect of grid resolution on the propagated endpoint.

\begin{table}[!htbp]\centering\ts
\caption{Nominal median solve time over 200 calls and FC-DSSN flight results}\label{tab:nom}
\begin{tabular*}{\linewidth}{@{\extracolsep{\fill}}lrrrrrrr@{}}
\toprule
& & \multicolumn{4}{c}{Complete solve time, ms} & \multicolumn{2}{c}{FC-DSSN}\\
\cmidrule(lr){3-6}\cmidrule(l){7-8}
Mission & $N$ & FC-DSSN & C-PIPG & OM-IPM & SCP-ECOS & $t_f$, s & Fuel, kg\\\midrule
Ascent & 100 & 0.0801 & 0.4948 & 2.3392 & 31.5142 & 361.68950 & 85501.978 \\
 & 200 & 0.1391 & 0.8091 & 4.2247 & 67.2790 & 361.70325 & 85505.228 \\
 & 400 & 0.2741 & 1.7518 & 8.1396 & 129.1308 & 361.70664 & 85506.031 \\
\addlinespace[2.5pt]
Landing & 31 & 0.0630 & 0.3478 & 0.9114 & 24.4731 & 18.11059 & 2909.104 \\
 & 61 & 0.0957 & 0.5994 & 1.6832 & 47.7615 & 18.10412 & 2908.299 \\
 & 121 & 0.1787 & 1.0824 & 3.2563 & 104.2014 & 18.10360 & 2908.307 \\
\bottomrule
\end{tabular*}
\end{table}

\subsection{Paired Monte Carlo comparison}\label{sec:mc}

All four methods passed the discrete terminal tests for every perturbed input on every grid. Table~\ref{tab:mc} includes all 500 cases in each comparison. The median paired speedup of FC-DSSN ranged from 5.55 to 6.42 over C-PIPG, 13.48 to 30.92 over OM-IPM, and 351.90 to 587.92 over SCP-ECOS. On the finest grids, the 95\% bootstrap intervals for the speedup over C-PIPG were [6.35, 6.48] in ascent and [6.33, 6.46] in landing. The smallest observed ratio of C-PIPG time to FC-DSSN time was 1.59 on the fine landing grid.

\begin{table}[!htbp]\centering\ts
\caption{Paired Monte Carlo results for 500 common initial states per mission}\label{tab:mc}
\begin{tabular*}{\linewidth}{@{\extracolsep{\fill}}llrrrrrr@{}}
\toprule
 & & \multicolumn{2}{c}{Time, ms} & \multicolumn{2}{c}{Relative to FC-DSSN} & \multicolumn{2}{c}{Iterations}\\
\cmidrule(lr){3-4}\cmidrule(lr){5-6}\cmidrule(l){7-8}
Grid & Method & Median & P95 & $S_m$ & 95\% interval & Outer & Inner\\\midrule
A-100 & FC-DSSN & 0.0763 & 0.1016 & 1.00 & --- & 5 & 15 \\
 & C-PIPG & 0.4854 & 0.8545 & 6.23 & [6.15, 6.31] & 8 & 325 \\
 & OM-IPM & 2.1892 & 2.9186 & 28.87 & [28.70, 29.00] & 13 & --- \\
 & SCP-ECOS & 31.2407 & 44.7174 & 385.78 & [382.82, 389.43] & 4 & 44 \\
\addlinespace[2.5pt]
A-200 & FC-DSSN & 0.1425 & 0.2056 & 1.00 & --- & 5 & 15 \\
 & C-PIPG & 0.9128 & 1.6474 & 6.37 & [6.27, 6.46] & 8 & 328.5 \\
 & OM-IPM & 4.4330 & 6.8218 & 30.92 & [30.78, 31.07] & 13 & --- \\
 & SCP-ECOS & 67.7201 & 93.6348 & 472.27 & [469.93, 474.27] & 4 & 50 \\
\addlinespace[2.5pt]
A-400 & FC-DSSN & 0.2654 & 0.2875 & 1.00 & --- & 5 & 15 \\
 & C-PIPG & 1.7173 & 3.0648 & 6.42 & [6.35, 6.48] & 8 & 327 \\
 & OM-IPM & 8.1294 & 9.4215 & 30.19 & [29.86, 30.55] & 12 & --- \\
 & SCP-ECOS & 137.4151 & 166.8830 & 504.59 & [498.11, 525.11] & 4 & 51 \\
\addlinespace[2.5pt]
L-31 & FC-DSSN & 0.0674 & 0.1170 & 1.00 & --- & 4 & 12 \\
 & C-PIPG & 0.3709 & 0.4586 & 5.55 & [5.45, 5.62] & 5 & 192 \\
 & OM-IPM & 0.9112 & 1.0493 & 13.48 & [13.33, 13.62] & 10 & --- \\
 & SCP-ECOS & 23.3209 & 28.0613 & 351.90 & [344.94, 356.69] & 5 & 55 \\
\addlinespace[2.5pt]
L-61 & FC-DSSN & 0.1035 & 0.1431 & 1.00 & --- & 4 & 12 \\
 & C-PIPG & 0.6482 & 0.7410 & 6.29 & [6.24, 6.33] & 5 & 192 \\
 & OM-IPM & 1.7474 & 1.9859 & 17.02 & [16.89, 17.17] & 10 & --- \\
 & SCP-ECOS & 48.9520 & 54.1173 & 473.42 & [469.78, 478.40] & 5 & 62 \\
\addlinespace[2.5pt]
L-121 & FC-DSSN & 0.1811 & 0.2736 & 1.00 & --- & 4 & 12 \\
 & C-PIPG & 1.1492 & 1.4607 & 6.39 & [6.33, 6.46] & 5 & 204 \\
 & OM-IPM & 3.4873 & 4.2923 & 18.81 & [18.63, 18.96] & 11 & --- \\
 & SCP-ECOS & 105.4097 & 125.5132 & 587.92 & [578.31, 594.64] & 5 & 71 \\
\bottomrule
\end{tabular*}
\tnote{A and L denote ascent and landing. The suffix gives the node count. Iteration counts are medians per trajectory. The outer column reports nonlinear interior-point iterations for OM-IPM and SCP iterations for the other methods. The inner column sums Newton, projected-gradient, or ECOS iterations over a trajectory. A dash indicates that the entry does not apply.}
\end{table}

\begin{figure}[!htbp]
\centering
\includegraphics[width=.96\linewidth]{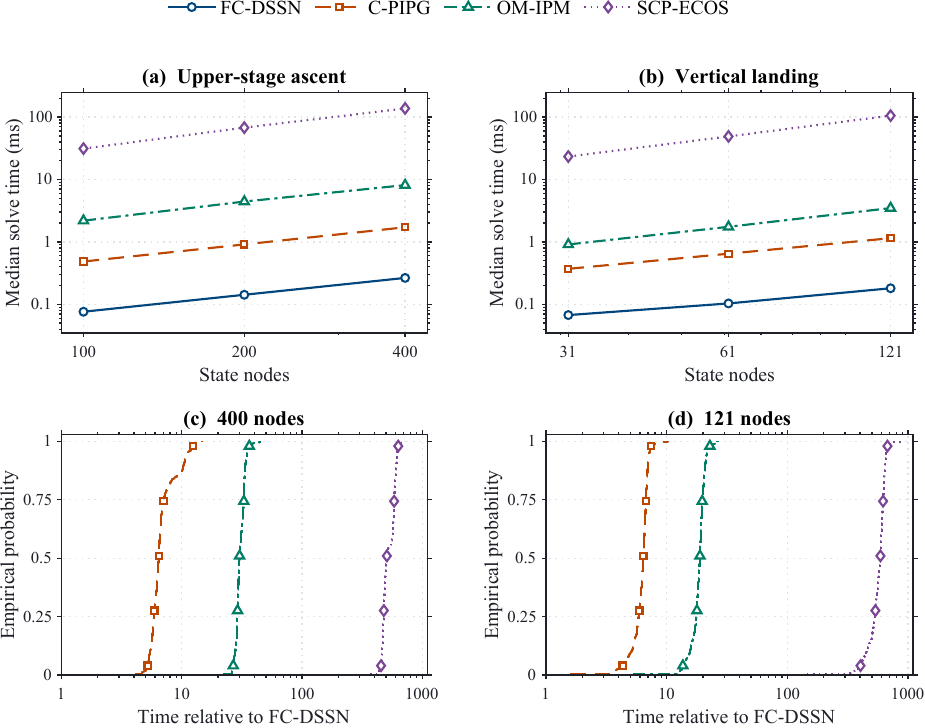}
\caption{Complete solve times across grids (top) and empirical distributions of paired time ratios on the finest grids (bottom). Each point in the upper panels summarizes 500 inputs. A ratio of ten means that the comparison method took ten times as long as FC-DSSN for that input. Both axes are logarithmic in the upper panels. The lower panels use a logarithmic time-ratio axis.}\label{fig:timing}
\end{figure}

The Newton system keeps the same dimension as the grid is refined, but propagation, thrust recovery, and matrix assembly still visit each control point. As Fig.~\ref{fig:timing} shows, increasing the ascent grid from 100 to 400 nodes raised the median FC-DSSN time by a factor of 3.48. Increasing the landing grid from 30 to 120 intervals raised it by a factor of 2.69. These measurements describe the tested grid range. Three resolutions per mission provide limited evidence about asymptotic scaling.

\subsection{Iteration counts and multiplier reuse}\label{sec:reuse}

C-PIPG provides the closest comparison because both condensed methods eliminate the state history. In 400-node ascent, C-PIPG required a median of eight outer iterations and 327 projected-gradient steps per trajectory. FC-DSSN required five outer iterations and 15 Newton steps. The corresponding counts in 121-node landing were five and 204 for C-PIPG and four and 12 for FC-DSSN. Each Newton step also evaluates local derivatives and assembles $M$. Both methods incur propagation and linearization costs. Consequently, the reduction in inner iterations exceeds the measured speedup. The timing ratios reflect the complete implementations, including their respective precision, regularization, and stopping rules.

\begin{figure}[!htbp]
\centering
\includegraphics[width=.96\linewidth]{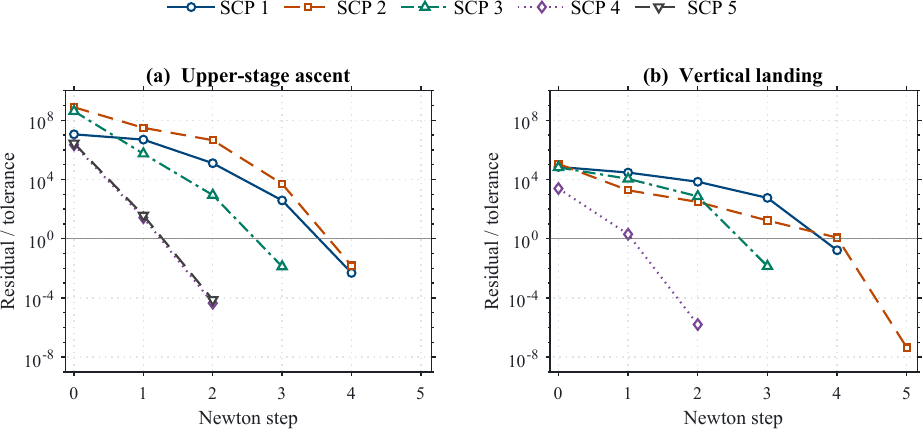}
\caption{Inner convergence on the nominal 400-node ascent and 121-node landing cases. Each curve starts at step zero of one SCP subproblem. Ordinates are $\norm F_\infty$ divided by the current tolerance. The horizontal line marks acceptance. Ascent has five outer iterations and landing has four.}\label{fig:newton}
\end{figure}

Figure~\ref{fig:newton} shows how the dual residual evolves within each nominal subproblem. Every new linearization changes the residual function and can change its tolerance. A reused multiplier can therefore give a larger normalized residual at the start of the second subproblem than at the start of the first. On both fine grids, the final nominal subproblem required just two Newton updates.

To isolate the effect of multiplier reuse, we repeated all 500 inputs on each grid with the terminal multipliers reinitialized at every outer iteration. All other settings were fixed. The default implementation reproduced the archived iteration counts exactly and fuel consumption to within $10^{-5}$~kg. All runs with reinitialization passed the solver checks. Table~\ref{tab:reuse} reports accepted Newton steps and residual evaluations, including trials during backtracking.

\begin{table}[!htbp]\centering\ts
\caption{Effect of reusing terminal multipliers within one solve. Entries are medians.}\label{tab:reuse}
\begin{tabular*}{.98\linewidth}{@{\extracolsep{\fill}}lrrrrrrr@{}}
\toprule
 & & \multicolumn{2}{c}{Newton steps} & \multicolumn{2}{c}{Residual evaluations} & \multicolumn{2}{c}{C-PIPG}\\
\cmidrule(lr){3-4}\cmidrule(lr){5-6}\cmidrule(l){7-8}
Mission & $N$ & Reuse & Reset & Reuse & Reset & Outer & Inner\\\midrule
Ascent & 100 & 15 & 20 & 20 & 25 & 8 & 325 \\
 & 200 & 15 & 20 & 20 & 25 & 8 & 328.5 \\
 & 400 & 15 & 20 & 20 & 25 & 8 & 327 \\
\addlinespace[2.5pt]
Landing & 31 & 12 & 14 & 17 & 18 & 5 & 192 \\
 & 61 & 12 & 14 & 16 & 18 & 5 & 192 \\
 & 121 & 12 & 14 & 16 & 18 & 5 & 204 \\
\bottomrule
\end{tabular*}
\end{table}

Reusing multipliers reduced the median Newton count from 20 to 15 in ascent and from 14 to 12 in landing. The largest absolute change in propellant consumption across paired runs was below 0.002~kg. This experiment isolates the effect of reuse on computational work. All reported times come from the original four-method benchmark.
\section{Trajectory Quality}\label{sec:quality}

\subsection{Orbit insertion}

\begin{figure}[!htbp]
\centering
\includegraphics[width=.90\linewidth]{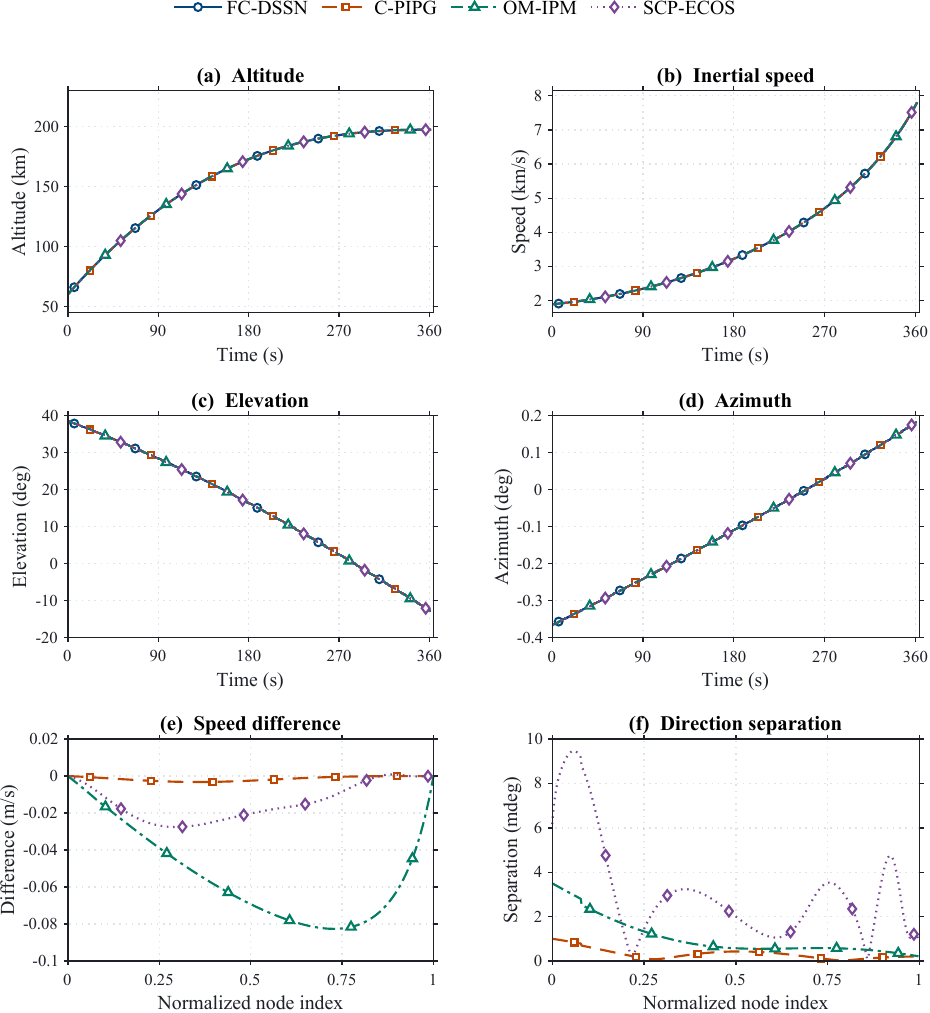}
\caption{Nominal upper-stage ascent at 400 nodes. Symbols identify selected samples on the curves. The lower panels show the signed speed difference (other method minus FC-DSSN) and angular separation from FC-DSSN in millidegrees. The normalized index is $k/(N-1)$. The final interval command is held to cutoff.}\label{fig:ascent}
\end{figure}

At the scale of the nominal ascent, the four solutions are nearly indistinguishable (Fig.~\ref{fig:ascent}). The stage starts at an altitude of about 60.1~km and accelerates from 1.89 to 7.81~km/s in the inertial frame. We measure thrust elevation from the fixed launch-frame $xz$ plane toward $+y$ and azimuth from $+x$ toward $+z$. The launch-frame vertical stays fixed as the local vertical rotates along the trajectory. A negative elevation late in flight is therefore compatible with ascent.

To resolve differences among the solutions, we compare speeds at equal node indices and thrust directions at equal interval indices. For the unit thrust directions $d_m,d_{\rm FC}$ of method $m$ and FC-DSSN, the angular separation is
\begin{equation}
 \delta\theta_{m,k}=\operatorname{atan2}\!\left(
 \norm{d_{m,k}\times d_{{\rm FC},k}},\,d_{m,k}\T d_{{\rm FC},k}\right).
 \label{eq:angle}
\end{equation}
This alignment preserves the fairing event when burn durations differ slightly. On the finest nominal ascent grid, the largest speed difference relative to FC-DSSN was 0.083~m/s and the maximum angular separation was below $0.010\degr$. The minimum thrust ratio exceeded 0.9999 across all ascent grids, methods, and inputs. Thus the unit-ball relaxation was nearly tight throughout the observed solutions.

\subsection{Vertical landing}\label{sec:switch}

\begin{figure}[!htbp]
\centering
\includegraphics[width=.90\linewidth]{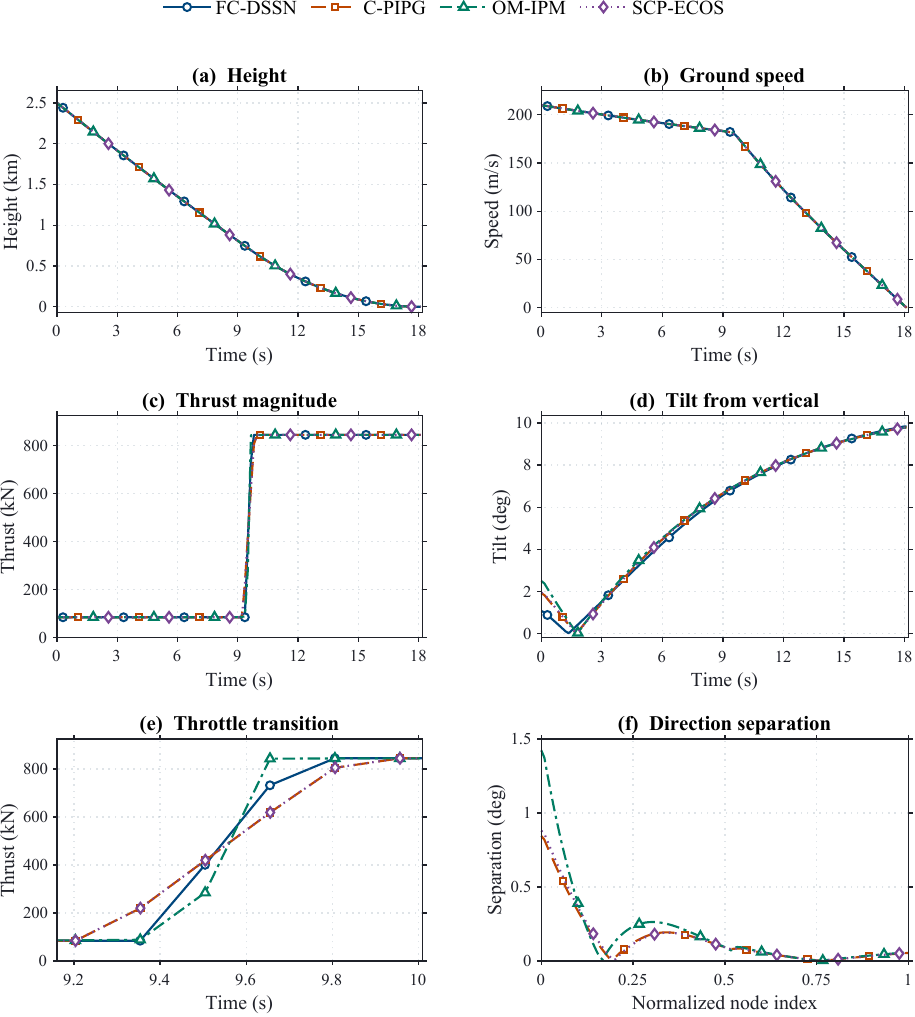}
\caption{Nominal vertical landing at 121 nodes. The lower left panel expands the switch without smoothing. The lower right panel measures direction separation from FC-DSSN at the same normalized node index. C-PIPG and SCP-ECOS nearly coincide through the transition.}\label{fig:landing}
\end{figure}

The landing vehicle initially commands minimum thrust and then throttles up to arrest its descent (Fig.~\ref{fig:landing}). The largest nominal deviation in direction from FC-DSSN was about $1.42\degr$ for OM-IPM, early in the burn when thrust was low. During high-thrust braking, the directions nearly coincided. The clearest difference among the methods was the duration of the throttle transition.

We define the transition time as the interval between 10 and 90\% of the usable thrust range. These crossings occur at $\sigma=0.19$ and $0.91$, respectively. We obtain both crossing times by linear interpolation. On the 121-node grid, each interval lasts approximately 0.151~s, so even the longest nominal transition spans only a few intervals. At 31 nodes, all methods give the same transition time of 0.925~s (Table~\ref{tab:switch}).

\begin{table}[!htbp]\centering\ts
\caption{Landing sensitivity to the FC-DSSN control weight}\label{tab:switch}
\begin{tabular*}{\linewidth}{@{\extracolsep{\fill}}rrrrrrrr@{}}
\toprule
 & \multicolumn{5}{c}{Nominal transition time, s} & \multicolumn{2}{c}{Mean fuel gap, kg}\\
\cmidrule(lr){2-6}\cmidrule(l){7-8}
$N$ & FC .003 & FC .005 & C-PIPG & OM-IPM & SCP-ECOS & FC .003 & FC .005\\\midrule
31 & 0.925 & 0.925 & 0.925 & 0.925 & 0.925 & 0.0121 & 0.0086 \\
61 & 0.329 & 0.637 & 0.636 & 0.309 & 0.636 & 0.1974 & -0.0059 \\
121 & 0.314 & 0.482 & 0.489 & 0.226 & 0.489 & 0.2005 & -0.0068 \\
\bottomrule
\end{tabular*}
\tnote{FC .003 and FC .005 denote $P_k=30w_q\omega_k$ with $w_q=0.003$ and 0.005. Fuel gap is C-PIPG minus the indicated FC-DSSN configuration, averaged over the same 500 inputs.}
\end{table}

{\interlinepenalty=10000
We repeated the landing experiment after changing only the FC-DSSN weight $w_q$ from 0.003 to the C-PIPG value of 0.005. All 1500 perturbed runs passed the solver tests. At 121 nodes, the nominal transition widened from 0.314 to 0.482~s, close to the C-PIPG value of 0.489~s. The mean paired fuel gap changed from $+0.2005$ to $-0.0068$~kg, and the median Newton count fell from 12 to 11.\par}

The proximal term penalizes the change from the previous iterate at each node. It introduces no penalty between adjacent commands. A larger weight can nevertheless slow the sharpening of the transition over successive iterations. With the stated stopping rule, matching this weight largely removed the mean fuel difference between the two methods.

\subsection{Trajectory dispersion and paired fuel differences}

To account for differences in fuel demand across flights, we subtract the FC-DSSN propellant consumption for each input before computing the quantiles in Table~\ref{tab:quality}. In ascent, the central 90\% of the C-PIPG differences ranged from $-0.9$ to $+1.1$~g. OM-IPM consumed 0.79~kg more on average, about $0.0009\%$ of the mean burn. In landing, the central 90\% of OM-IPM differences spanned both signs. OM-IPM also had the smallest maximum scaled landing residual.

\begin{table}[!htbp]\centering\ts
\caption{Paired trajectory quality at 400 ascent nodes and 121 landing nodes}\label{tab:quality}
\begin{tabular*}{\linewidth}{@{\extracolsep{\fill}}llrrrrr@{}}
\toprule
 & & \multicolumn{3}{c}{Propellant, kg} & & \\
\cmidrule(lr){3-5}
Mission & Method & Mean & Mean gap & Gap [P5, P95] & Max $E$ & P95 angle, deg\\\midrule
Ascent & FC-DSSN & 85506.5313 & --- & --- & 0.0160 & --- \\
 & C-PIPG & 85506.5315 & 0.00015 & [-0.0009, 0.0011] & 0.9954 & 0.00389 \\
 & OM-IPM & 85507.3208 & 0.78947 & [0.7625, 0.9156] & 0.0542 & 0.00403 \\
 & SCP-ECOS & 85506.5335 & 0.00214 & [0.0005, 0.0042] & 0.3468 & 0.01332 \\
\addlinespace[2.5pt]
Landing & FC-DSSN & 2914.7721 & --- & --- & 0.9761 & --- \\
 & C-PIPG & 2914.9726 & 0.20051 & [0.0579, 0.2859] & 0.1406 & 0.92293 \\
 & OM-IPM & 2914.7878 & 0.01577 & [-0.0904, 0.1256] & $1.6\cdot 10^{-5}$ & 2.77183 \\
 & SCP-ECOS & 2914.9892 & 0.21713 & [0.0845, 0.3015] & 0.0679 & 0.92675 \\
\bottomrule
\end{tabular*}
\tnote{The gap is the method value minus FC-DSSN. $E$ is the discrete measure in Eq.~\eqref{eq:ea} or \eqref{eq:el}. The angle column gives the 95th percentile of each trajectory's maximum separation from FC-DSSN. Each row contains 500 cases.}
\end{table}

\begin{figure}[!htbp]
\centering
\includegraphics[width=.96\linewidth]{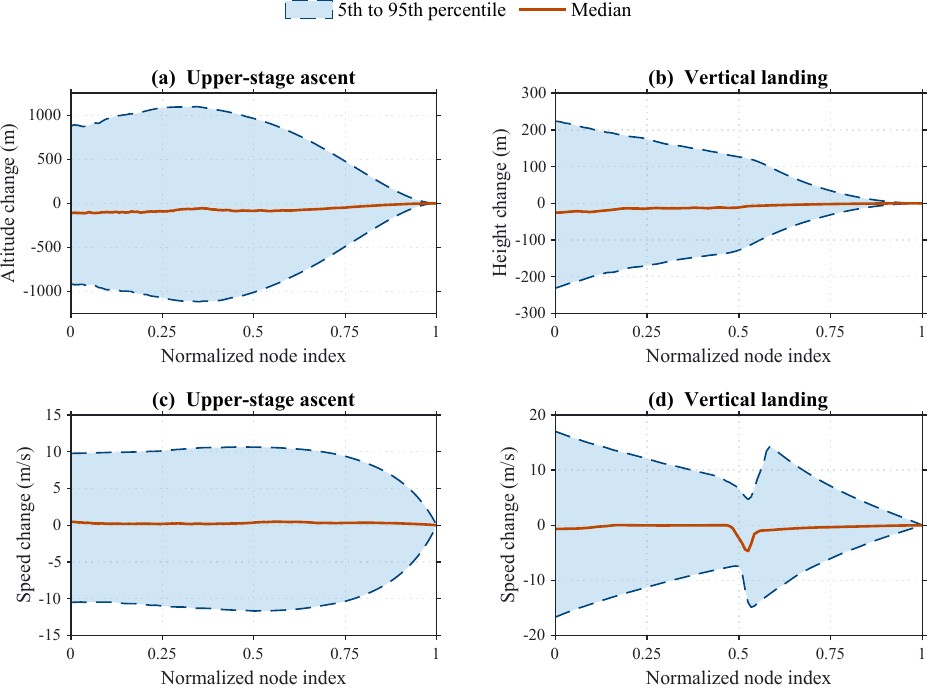}
\caption{FC-DSSN state deviations from the corresponding nominal trajectory at 400 ascent nodes and 121 landing nodes. The shaded bands show pointwise 5th and 95th percentiles over 500 inputs. The center curve is the median. The abscissa aligns equal node indices, including the ascent jettison event.}\label{fig:envelope}
\end{figure}

In Fig.~\ref{fig:envelope}, the ascent altitude band widens as velocity perturbations accumulate and narrows near cutoff. The landing speed band changes rapidly as some vehicles reach full thrust while others are still throttling up. These percentiles describe dispersion at each node. Individual flights can cross the pointwise bounds.

\section{Terminal Accuracy after Independent Propagation}\label{sec:propagation}

\subsection{Effect of grid resolution}

To assess the effect of discretization, we applied Eqs.~\eqref{eq:ea} and \eqref{eq:el} to the independently propagated endpoints. Table~\ref{tab:continuous} reports results for the original commands without terminal correction or reoptimization.

\begin{table}[!htbp]\centering\ts
\caption{Independent propagation of 500 trajectories per method on each grid}\label{tab:continuous}
\begin{tabular*}{\linewidth}{@{\extracolsep{\fill}}lrrrrrrr@{}}
\toprule
 & & \multicolumn{2}{c}{FC-DSSN P95 errors} & \multicolumn{4}{c}{Inputs with $E<1$ after propagation}\\
\cmidrule(lr){3-4}\cmidrule(l){5-8}
Mission & $N$ & \shortstack[r]{Perigee (m)\\Position (m)} & \shortstack[r]{Apogee (m)\\Speed (m/s)} & FC-DSSN & C-PIPG & OM-IPM & SCP-ECOS\\\midrule
Ascent & 100 & 24.80 & 3447.6 & 0 & 0 & 0 & 0 \\
 & 200 & 6.01 & 853.6 & 0 & 0 & 0 & 0 \\
 & 400 & 1.50 & 212.3 & 0 & 0 & 0 & 0 \\
\addlinespace[2.5pt]
Landing & 31 & 0.720 & 0.0605 & 402 & 420 & 407 & 405 \\
 & 61 & 0.175 & 0.0165 & 499 & 500 & 500 & 500 \\
 & 121 & 0.039 & 0.0060 & 500 & 500 & 500 & 500 \\
\bottomrule
\end{tabular*}
\tnote{The upper P95 labels refer to absolute apsis altitude errors in ascent. The lower labels refer to Euclidean position and velocity errors in landing. Counts use the three orbital tests in Eq.~\eqref{eq:ea} or the six componentwise touchdown tests in Eq.~\eqref{eq:el}.}
\end{table}

No propagated ascent trajectory met the one-meter apsis tolerances on any of the three grids. The P95 absolute apogee error for FC-DSSN fell from 3447.6 to 853.6 and then to 212.3~m. The factor of approximately four at each refinement is consistent with the second-order trapezoidal rule. At 400 nodes, the four methods gave P95 values between 212.2 and 212.4~m. The change from 200 to 400 nodes thus exceeded 640~m for FC-DSSN, whereas switching solvers at 400 nodes changed this statistic by only about 0.2~m.

\begin{figure}[!htbp]
\centering
\includegraphics[width=.96\linewidth]{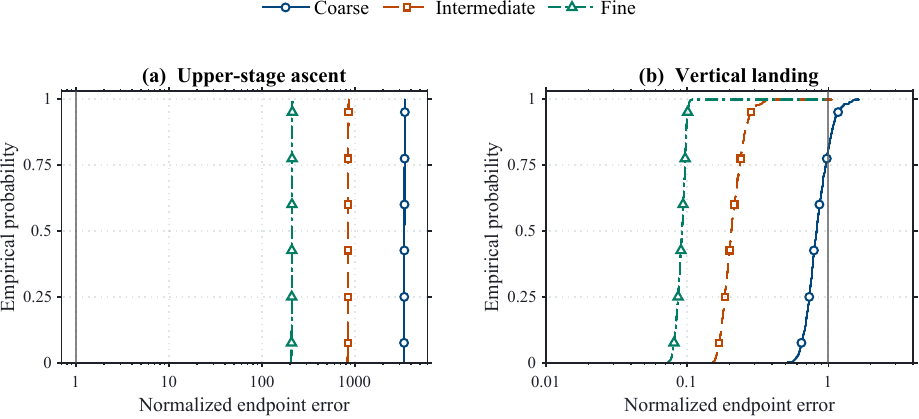}
\caption{Empirical distributions of FC-DSSN endpoint error after independent propagation. The vertical line at one marks the acceptance threshold. Coarse, intermediate and fine denote 100, 200 and 400 nodes for ascent and 31, 61 and 121 for landing. Each curve uses all 500 initial states.}\label{fig:replay}
\end{figure}

For landing, 402 of 500 FC-DSSN trajectories met the componentwise touchdown tolerances at 31 nodes, 499 at 61 nodes, and 500 at 121 nodes (Fig.~\ref{fig:replay}). The single miss at 61 nodes had $E_L=1.066$. At 121 nodes, all four methods met the touchdown tolerances in every trial.

\subsection{Source of the ascent velocity discrepancy}

The nearly identical apogee errors suggest a common source in the transcription. On each ascent interval, thrust is constant and mass decreases linearly from $m_k^+$ to $m_{k+1}^-$. The superscripts distinguish the two sides of a mass discontinuity. The exact and trapezoidal thrust contributions to velocity are
\begin{equation}
 \Delta v^{\rm int}_{T,k}
 =\frac{T_0 q_k}{\dot m_p}\log\frac{m_k^+}{m_{k+1}^-},
 \qquad
 \Delta v^{\rm trap}_{T,k}
 =\frac{T_0 q_k\Delta t_k}{2}
 \left(\frac{1}{m_k^+}+\frac{1}{m_{k+1}^-}\right).
 \label{eq:impulse}
\end{equation}
The reciprocal of a positive, linearly decreasing mass is convex. Trapezoidal quadrature therefore overestimates the velocity gain along thrust, especially near cutoff as mass falls. Let $b_T$ be the sum of the trapezoidal increments minus the exact increments in Eq.~\eqref{eq:impulse}. Let $\delta v_f$ be the discrete cutoff velocity minus the independently propagated value for the same command.

\begin{table}[!htbp]\centering\ts
\caption{Ascent velocity discrepancy for the nominal FC-DSSN command}\label{tab:impulse}
\begin{tabular*}{.94\linewidth}{@{\extracolsep{\fill}}rrrrr@{}}
\toprule
$N$ & $\norm{b_T}$, m/s & $\norm{\delta v_f}$, m/s & $\norm{\delta v_f-b_T}$, m/s & Apogee error, m\\\midrule
100 & 1.00404 & 0.98726 & 0.01797 & -3410.27 \\
200 & 0.24849 & 0.24434 & 0.00445 & -844.35 \\
400 & 0.06180 & 0.06077 & 0.00111 & -210.01 \\
\bottomrule
\end{tabular*}
\end{table}

For the nominal 400-node solution, the cutoff velocity discrepancy had a magnitude of 0.06077~m/s. Subtracting $b_T$ reduced the remaining vector difference to 0.00111~m/s (Table~\ref{tab:impulse}). Across all three grids and all 500 perturbed FC-DSSN inputs per grid, $\norm{\delta v_f-b_T}/\norm{\delta v_f}$ stayed below 1.84\%. The remainder includes the effect of gravity quadrature and changes in the position history on gravitational acceleration.

Nominal cutoff occurs near perigee. At fixed perigee radius $r_p$, the vis-viva relation and $r_a=2a-r_p$ give the sensitivity of apogee radius $r_a$ to perigee speed $v_p$ as
\begin{equation}
 \frac{\dd r_a}{\dd v_p}=\frac{4a^2v_p}{\mu} .
\end{equation}
At the target orbit, this sensitivity is about 3.4~km per m/s. A tangential error of 0.061~m/s would shift apogee by roughly 0.21~km, consistent with the observed scale. This estimate diagnoses the error in the returned trajectory. Testing the exact integral in the optimizer would require a new transcription and a new solve.
\section{Conclusions}

FC-DSSN coordinates the thrust history through a small set of multipliers. Eliminating the linearized states, thrust vectors, and duration leaves four Newton unknowns in ascent and six in landing. The fourth ascent multiplier regularizes the eccentricity vector. In both missions, active thrust limits enter through local sensitivities, so the order of the Newton system stays fixed as the grid is refined.

Across 500 perturbed inputs per mission, median paired speedups over C-PIPG were 6.42 at 400 ascent nodes and 6.39 at 121 landing nodes. Reusing multipliers reduced Newton iterations, and matching the landing control weight largely removed the mean fuel gap. These timings compare complete trajectory solves. Isolating the speedup due to the inner algorithm would require timing identical convex subproblems at matched accuracy.

All four methods met the touchdown tolerances after independent propagation in every 121-node landing. In ascent, the P95 apogee error at 400 nodes remained near 212~m. Equation~\eqref{eq:impulse} traces most of the cutoff velocity discrepancy to thrust quadrature. The priority for this mission is to improve the transcription and verify the propagated orbit. Flight deployment would also require closed-loop tests under model uncertainty and timing measurements on the target hardware.
\appendix
\section{Implementation of the Local Response}\label{sec:deriv}

\subsection{Active thrust limits}

When neither the cone nor the lower plane is active, let $l=\norm z$, $e_z=z/l$ for $l>0$, and $a=\clip((l-\gamma)/P,0,1)$. Differentiating $q=a e_z$ gives
\begin{equation}
 J=a'e_z e_z\T+\frac{a}{l}(I-e_z e_z\T),\qquad
 a'=\begin{cases}1/P,&0<a<1,\\0,&\text{on a saturated branch}.\end{cases}
\end{equation}
At zero use the limiting branch in Eq.~\eqref{eq:ball} or \eqref{eq:soft}. On the cone boundary let $\xi=(I-e_y e_y\T)z$, $b_h=\norm\xi>0$, and $s=\xi/b_h$. The optimal direction is $d_c=\cos\alpha\,e_y+\sin\alpha\,s$ with $\alpha=45\degr$. Using $d_c\T z$ in place of $l$ gives
\begin{equation}
 J=a'd_c d_c\T+\frac{a\sin\alpha}{b_h}(I-e_y e_y\T-ss\T).
\end{equation}

On the active minimum plane in Eq.~\eqref{eq:tangent}, put $s_t=u_t/\norm{u_t}$ and $Q=I-n_kn_k\T$. On the unclipped branch,
\begin{equation}
 \ell'=\left[P_k+\frac{\gamma_k\sigma_0^2}{(\sigma_0^2+\ell^2)^{3/2}}\right]^{-1},
 \qquad J_k=\ell's_ts_t\T+\frac{\ell}{\norm{u_t}}(Q-s_ts_t\T).
\end{equation}
At the upper cap set $\ell'=0$. At $\norm{u_t}=0$ use $Q/(P_k+\gamma_k/\sigma_0)$. When both plane and cone bind, denote the map in Eq.~\eqref{eq:soft} by $\Phi^0$. Solve $n_k\T\Phi^0(z_k+\eta n_k)=\sigma_0$ for $\eta\ge0$ by bisection. The left side is nondecreasing because the derivative of $\Phi^0$ is positive semidefinite. With $J_0$ evaluated at the shifted argument, differentiation gives
\begin{equation}
 J_k=J_0-\frac{(J_0n_k)(J_0n_k)\T}{n_k\T J_0 n_k}
 \quad\text{when } n_k\T J_0 n_k>0 .
\end{equation}
A zero denominator implies zero normal response. At a switch, use a limiting derivative from a regular branch.

\subsection{Landing multiplier initialization}\label{sec:seed}

For initialization only, we linearize $\norm{q_k}$ at $\bq_k$ and omit local bounds. Equation~\eqref{eq:F} then gives
\begin{equation}
 \left(D+\frac{hh\T}{w_t}+\sum_k\frac{K_kK_k\T}{P_k}\right)\lambda^0
 =r_c-\frac{h c_\tau}{w_t}-\sum_k\frac{\gamma_k}{P_k}K_kn_k .
\end{equation}
The first residual evaluation enforces all thrust bounds. The reset runs recompute this estimate in landing and the time-balancing estimate in ascent at every subproblem, with identical reference updates and feasibility tests.
\begingroup\singlespacing
\setlength{\bibsep}{6pt plus 1pt minus 1pt}

\endgroup
\end{document}